\documentclass[11pt,a4paper]{article}

\usepackage[utf8]{inputenc}
\usepackage[T1]{fontenc}
\usepackage{amsmath}
\usepackage{amssymb}
\usepackage{amsthm}
\usepackage{mathtools}
\usepackage{booktabs}
\usepackage[style=alphabetic]{biblatex}
\usepackage{hyperref}
\usepackage{orcidlink}
\usepackage{graphicx}
\usepackage{geometry}
\usepackage{authblk}

\makeatletter
\newcommand{\inputrows}[1]{\csname @@input\endcsname #1 }
\makeatother
\newcommand{\E}{\mathbb{E}}
\newcommand{\D}{\mathrm{d}}
\newcommand{\Rea}{\operatorname{Re}}
\newcommand{\Ima}{\operatorname{Im}}
\newcommand{\e}{\mathrm{e}}
\newcommand{\Var}{\operatorname{Var}}
\newcommand{\cov}{\operatorname{cov}}
\newcommand{\R}{\mathbb{R}}
\newcommand{\Z}{\mathbb{Z}}
\newcommand{\N}{\mathbb{N}}
\newcommand{\Bt}{\widetilde{B}}

\newtheorem{theorem}{Theorem}[section]
\newtheorem{lemma}[theorem]{Lemma}
\newtheorem{proposition}[theorem]{Proposition}
\newtheorem{corollary}[theorem]{Corollary}
\theoremstyle{definition}

\newtheorem{example}[theorem]{Example}
\theoremstyle{remark}
\newtheorem{remark}[theorem]{Remark}

\renewbibmacro*{doi+eprint+url}{%
  \iftoggle{bbx:doi}
    {\printfield{doi}}
    {}%
  \newunit
  \iftoggle{bbx:eprint}
    {\usebibmacro{eprint}}
    {}%
  \newunit
  \iftoggle{bbx:url}
    {\iffieldundef{doi}
       {\printfield{url}}
       {}}%
    {}%
}

\title{Some Explicit Non-Asymptotic Error Bounds for Sheppard's Corrections to the Mean and Variance}
\author{Matthias Plaue\,\orcidlink{0000-0002-6468-2878}}
\author{Maurilio Gutzeit\,\orcidlink{0000-0001-7546-6938}}
\affil{IU International University of Applied Sciences\\ \texttt{\{matthias.plaue,\,maurilio.gutzeit\}@iu.org}}
\date{}

\begin{document}

\maketitle

\begin{abstract}
Sheppard's corrections adjust the mean and variance of rounded or binned data for the bias introduced by quantization. Without additional assumptions on the true law, the bounds on the residual error are of order $\eta$, the bin width in standard deviations, and cannot be improved. However, we also show that if the residual error is not of smaller order than $\eta^2$, the probability density necessarily has jumps, provided its derivative has no singular continuous part. If the density has finite total variation, we give sharp bounds of order $\eta^2$: the bias of the mean is at most $\eta^2/(16\sqrt{e_1})$ standard deviations and the relative error of the variance at most $\eta^2(1+3V_1)/24$ to leading order, where $e_1 \in (0,3]$ is a total variation index maximal for uniform laws, and $V_1 \ge 1$ is bounded by $1/\sqrt{e_2}$, with $e_2$ the efficiency of the sample mean, or through $e_1$ for unimodal laws, and through $e_1$ and the support radius for laws of bounded support.
\end{abstract}

{\sloppy\noindent\textbf{Keywords.} Sheppard's corrections; rounded data; binned data; grouped data; Euler--Maclaurin formula; periodic Bernoulli functions; total variation; Fisher information; non-asymptotic bounds.\par}


\section{Introduction}\label{sec:intro}

In this work, we study an absolutely continuous random variable $X$, for which we only have access to the values $X^\ast$ that have been rounded, or binned to a grid with bin width $h>0$. Sheppard's corrections \cite{Sheppard1897} relate the first two moments of $X^\ast$ and $X$:
\[
\E[X] \approx \E[X^\ast],\qquad\Var[X] \approx \Var[X^\ast] - h^2/12.
\]

The corrections are classically held to be adequate if (i) the density and several of its derivatives go smoothly to zero at the ends of the range of $X$, or, for infinite range, at finite points carrying almost all of the probability, (ii) the sample size is neither too small nor too large, say $5 < N < 100$, and (iii) the bin width is not too large, say $h < 1.6\,\sigma$---cf.~\cite[Section~3]{Heitjan1989}. Condition (ii) reflects that for large samples, the sampling error falls below the residual of Sheppard's corrections, which then dominates. We aim to quantify that residual through bounds that also apply in the regime that the classical conditions exclude.

The quantities bounded are the bias of the corrected mean, $\E[X^\ast] - \E[X]$, and the residual of the corrected variance, $\Var[X^\ast] - h^2/12 - \Var[X]$. Writing $\sigma^2 \coloneqq\Var[X]$, and $\eta \coloneqq h/\sigma$ for the relative bin width in order to define a natural scale, assuming $\sigma^2<\infty$, the following elementary bounds always hold (Proposition~\ref{prop:elementary}):
\[
\frac{\left|\E[X^\ast] - \E[X]\right|}{\sigma} \le \frac{\eta}{2},
\qquad
\frac{\left|\Var[X^\ast] - \frac{h^2}{12} - \Var[X]\right|}{\Var[X]} \le \eta + \frac{\eta^2}{6}.
\]
Both bounds are sharp and make no additional assumption on the law of $X$, but they are of order $\eta$ and thus uninformative.

If the law of $X$ is known---for example, $X$ follows a uniform, normal, or exponential law---we can often give explicit, tight bounds or even explicit, closed forms for the residual (Examples~\ref{ex:uniform}, \ref{ex:exponential} and~\ref{ex:normal}; cf.\ \cite{Kollar1994,Tricker1984,Tricker1984b}).

Both types of bounds leave much to be desired: The elementary bounds, using no assumptions, only reflect the worst case, where the density of $X$ is highly concentrated at selected positions within the grid. Bounds for known laws, on the other hand, only demonstrate specific cases.

The main contributions of this work are bounds of order $\eta^2$ that only rest on assumptions on the regularity of the density and certain dimensionless shape parameters such as the following:
\begin{equation}\label{eq:level2}
\begin{aligned}
\frac{\left|\E[X^\ast] - \E[X]\right|}{\sigma} &\;\le\; \frac{\eta^2}{16\sqrt{e_1}} \;\le\; \frac{\eta^2}{16\sqrt{e_2}},\\
\frac{\left|\Var[X^\ast] - \frac{h^2}{12} - \Var[X]\right|}{\Var[X]} &\;\le\; \frac{\eta^2}{24}\,(1+3V_1) + \frac{\eta^3}{18\sqrt{3e_1}} + \frac{\eta^4}{256\,e_1}
\end{aligned}
\end{equation}
The shape parameters, invariant under affine changes of $X$, are given by:
\[
e_1 \coloneqq  \frac{1}{\sigma^2\,V_0^2} \in (0,3],
\qquad
e_2 \coloneqq  \frac{1}{\sigma^2\,I_2} \in [0,1],
\]
with total variation $V_0=\int|p'|(\D x)$ and Fisher information $I_2 = \int_{\{p>0\}} p'^2/p\,\D x$; $V_1 \ge 1$ is another functional of the density with $V_1 \le 1/\sqrt{e_2}$. The indices are ordered, $e_2 \le e_1$; $e_1 = 3$ characterizes the uniform law and $e_2 = 1$ the normal law, and $e_2$ is the classical efficiency of the sample mean. For unimodal laws, $V_1$ is bounded through $e_1$ alone, and for laws of bounded support through $e_1$ and the support radius.

The paper is organized as follows. Section~\ref{sec:related_work} places the paper among exact formulas, results for specific laws, asymptotic corrections and non-asymptotic bounds. Section~\ref{sec:shape_rec} introduces definitions and conventions, in particular the shape functionals, for which Section~\ref{sec:bounds_shape} provides some inequalities. Section~\ref{sec:exact} derives exact formulas that relate the mean and variance based on integrals of periodic Bernoulli functions which form the basis for proving the bounds in Section~\ref{sec:main}, first without further assumptions and then subject to constraints on the shape functionals. Section~\ref{sec:asymptotics} proves a result that shows that sufficiently regular densities give rise to small asymptotic residual error. Section~\ref{sec:numerics} compares the bounds numerically with the exact residual error for the standard laws of Table~\ref{tab:params}. Section~\ref{sec:conclusion} concludes with a summary, and remarks on future directions.

\section{Related Work}\label{sec:related_work}

The effect of rounding on the moments of a law has been studied from four angles: exact formulas and expansions for general laws, exact formulas or tight bounds for specific families of laws, asymptotic corrections, of which Sheppard's are the prototype, and non-asymptotic error bounds. The present paper contributes to the last two. For the wider literature on grouped and rounded data we refer to the reviews \cite{Heitjan1989,Schneeweiss2010}, and for the history of the corrections to \textcite{Hald2001}: the correction for grouping is the sum of Sheppard's term \cite{Sheppard1897}, which depends only on the bin width, and a term periodic in the position of the grid, whose Fourier series goes back to Bruns and to Fisher. The periodic term is the residual studied here.

\emph{Exact formulas.} For a given grid, the residual is a function of the characteristic function $\varphi$ of $X$ at the points $2\pi n/h$. \textcite{Janson2006} gives the characteristic function of the rounded variable and, under explicit conditions on $\varphi$, the expansion of its moments of every order; Proposition~\ref{prop:fourier} below restates the first two moments in centered form. The series for the mean and the second moment, for every alignment, are older: \textcite{Tricker1984} derives them from the characteristic function of the rounded variable \cite[(10)]{Watts1962} and notes that the corrections are exact if $\varphi(t) = 0$ for $|t| \ge 2\pi/h$, and in the theory of quantization they are standard \cite{Sripad1977,Kollar1994}; \textcite[Theorem~1]{Samsonov2019} and \textcite[Lemma~4]{UshakovUshakov2017} rederive them for rounding to the nearest integer. The classical form of the same expansions is the Euler--Maclaurin formula, whose remainder involves the periodic Bernoulli functions of Lemma~\ref{lem:rep} below \cite{Kendall1938}.

\emph{Specific laws.} For particular families the residual is known exactly or tightly: Fisher's series for the mean of the grouped normal law \cite[Section~4]{Hald2001}; the maximal errors of the mean and the uncorrected variance for the normal, Laplace and gamma laws \cite{Tricker1984}, and closed forms for the exponential law for every position of the grid \cite{Tricker1984b}; for the uniform law on an interval of length $L$, the worst case $h^2/(8L)$ of the bias of the mean over the position of the grid and the extremes $h^2/12$ and $-h^2/6$ of the residual of the second moment for $L \gg h$ \cite{Kollar1994}; bounds of order $\e^{-2\pi^2\sigma^2/h^2}$ on the bias of the mean for the normal law \cite[Theorem~6]{UshakovUshakov2017}, \cite[Theorem~1]{UshakovUshakov2022}; and, for the normal, triangular and Laplace laws, upper bounds on this bias and lower bounds on its worst case over the position of the grid \cite[Theorems~1 and~2]{UshakovUshakov2017b}. These laws serve as illustrations here: Examples~\ref{ex:uniform}, \ref{ex:exponential} and~\ref{ex:normal} rederive the formulas from the exact representation of Section~\ref{sec:exact}, Proposition~\ref{prop:normal} sharpens the normal bound slightly, and Section~\ref{sec:numerics} compares the general bounds with the exact residuals of these and other standard laws.

\emph{Asymptotic corrections.} Sheppard's corrections keep the non-oscillating part of the expansions above. The classical conditions under which the rest is negligible on a given grid are those of \textcite{Kendall1938}: if the density and its first $k$ derivatives vanish at the ends of a finite range (``terminal contact''), then, under a boundedness condition, the corrected moment of order $s$ is accurate to the order $h^k$ whenever $2\lfloor s/2\rfloor < k$. Averaged over a random position of the grid, the corrections to moments about a fixed point need no contact condition, whereas moments about the grouped mean acquire an additional term \cite{Carver1936,Craig1941}, the average over the alignment of $(\E[X^\ast] - \E[X])^2$ in \eqref{eq:identity} below \cite[Remark~2.5]{Janson2006}. Without terminal contact the corrections fail: modified corrections exist for this case \cite[\S\,14]{Kendall1938}, the derivation of the corrections from the likelihood fails when a finite terminal lies within a cell \cite[Section~6]{Lindley1950}, and for densities that are constant on the cells the correction to the variance is exactly reversed \cite[(12)]{Norton1938}, \cite[(5)]{Vardeman2005}, i.e., the residual is $-h^2/6$ in that case. \textcite{Dempster1983} examine the corrections in regression as first-order maximum likelihood adjustments and note their failure for uniformly distributed covariates. Theorem~\ref{thm:atoms} below gives the general form of the term of order $h^2$: if the derivative of the density has no singular continuous part, the term is carried by the jumps of the density, and both residuals are $o(h^2)$ for densities without jumps.

\emph{Non-asymptotic bounds.} General bounds for a fixed bin width are more recent, with one exception: \textcite{Norton1938} gives limits for the true moments that hold whatever the form of the law, in terms of the grouped moments, by moving the frequency of each cell to one of its endpoints \cite[\S\,17]{Kendall1938}; his bound for the mean is that of Proposition~\ref{prop:elementary} below, whose bound for the variance, unlike his \cite[(11)]{Norton1938}, does not depend on an origin and is sharp. Bounds of order $h^2$ need a hypothesis on the law. For laws symmetric about their mean with $|\varphi(t)| \le C\,|t|^{-\gamma}$, $\gamma > 0$, \textcite{Kollar1994} bounds the series for the mean termwise by $2C\,\zeta(\gamma+1)(h/2\pi)^{\gamma+1}$, with $\zeta$ the Riemann zeta function. \textcite{UshakovUshakov2018} obtain the same bound without the symmetry assumption for $m$ times differentiable densities, with $\gamma = m+1$ and $C$ the total variation of $p^{(m)}$, as a bound on the limiting bias of the sample mean of rounded observations; for $m = 0$ it reads $|\E[X^\ast] - \E[X]| \le \tfrac{h^2}{12}V_0$ and holds for every alignment \cite[Lemma~5]{UshakovUshakov2017}. \textcite{Chen2021} treats rounding to non-uniformly spaced sets and, by integrating the rounding error over the level sets of the density, obtains bounds of order $h^2$ on the moments. In \cite{UshakovUshakov2017,Ushakov2020,Samsonov2019} the bounds and series above serve to analyze noise deliberately added before rounding: noise whose law has a uniform component of width $h$ removes the bias of the sample mean, suitable noise also removes the rounding error of the second sample moment, and other noise leaves a bias bounded through the total variation of its density. \textcite{UshakovUshakov2022} find by simulation that, for $h \le 0.1\sigma$, tests of normality and of exponentiality based on sample moments keep their level in large samples far better than tests based on order statistics or on the empirical distribution function. Theorems~\ref{thm:mean} and~\ref{thm:var} below give explicit bounds of order $h^2$ on both the bias of the mean and the residual of the variance, for every alignment and under bounded-variation hypotheses alone: the constant $\tfrac1{12}$ of the bound on the mean becomes $\tfrac1{16}$, which is attained by uniform laws, and the constants of all bounds are expressed through dimensionless shape parameters of the density, the total variation index $e_1$, the efficiency $e_2$ of the sample mean and the functional $V_1$, whose relations are the subject of Section~\ref{sec:bounds_shape}.

\section{Shape Functionals and Regularity Conditions}\label{sec:shape_rec}

Throughout, we write $\mu \coloneqq  \E[X]$, $\sigma^2 \coloneqq  \Var[X]$. We further assume that $X$ is absolutely continuous with density $p$ and has finite variance, thus $0<\sigma^2<\infty$.

If $p$ is a function of bounded variation, we define the following family of functionals ($k \ge 0,\ c \in \R$):
\[
V_k(c) \coloneqq  \int_\R |x-c|^k\,|p'|(\D x),
\]
where $p'$ is the distributional derivative, a finite signed measure, and $|p'|$ its total variation measure; $V_0=V_0(c)$ is the total variation of $p$. The Lebesgue decomposition of $p'$, with respect to Lebesgue measure, is denoted as follows:
\[
p'=p_\text{ac}'+p_\text{s}'\quad\text{with}\quad p_\text{s}'=p_\text{sc}'+p_\text{pp}',
\]
with absolutely continuous part $p_\text{ac}'$, whose Lebesgue density we denote by the same symbol, and singular part $p_\text{s}'$; singular continuous part $p_\text{sc}'$ and pure point part $p_\text{pp}'$.

Furthermore, we write $\widetilde{V}_1(c)$ for the total variation of $\widetilde{p}_c(x) \coloneqq  (x-c)\,p(x)$; written out explicitly:
\[
\widetilde{V}_1 (c)\coloneqq \int_\R |\widetilde{p}_c\,'|(\D x).
\]
We single out the values centered at the mean of $X$: $V_k \coloneqq  V_k(\mu)$, $\widetilde{p}\coloneqq \widetilde{p}_\mu$, and $\widetilde{V}_1 \coloneqq  \widetilde{V}_1(\mu)$. A density is determined only almost everywhere; we use the right-continuous representative, for which the pointwise variation is the essential variation \cite[Section~7]{Bobkov2022}.

If $p$ is locally absolutely continuous, let $\rho \coloneqq p'/p$ be its score and define ($k \ge 1$):
\[
I_k \coloneqq  \E|\rho(X)|^k \in [0,\infty]
\]
For $k=1$ and $k=2$ specifically:
\[
I_1=\int_\R \left|p'(x)\right|\,\D x,\quad I_2=\int_{\{x|p(x)>0\}} \frac{p'(x)^2}{p(x)}\,\D x
\]
If $p$ is not locally absolutely continuous, we put $I_2 \coloneqq \infty$ \cite[Section~1]{Bobkov2022}. Note that $I_1$ equals the total variation, and $I_2$ is the Fisher information for location \cite[Theorem~4.2]{HuberRonchetti2009}: the Fisher information about the shift $\tau$ in the location family $p(\,\cdot-\tau)$, $\tau \in \R$, generated by $p$. It is a functional of $p$ alone and not to be confused with the Fisher information about other parameters, such as a rate or a shape parameter, of a parametric family containing $p$.

We define the total variation shape index $e_1$ (if $V_0<\infty$), and the Fisher information shape index $e_2$:
\[
e_1 \coloneqq \frac{1}{\sigma^2 V_0^2},\quad e_2 \coloneqq \frac{1}{\sigma^2 I_2},
\]
with $e_2 \coloneqq 0$ if $I_2 = \infty$. The shape parameters $V_1$, $\widetilde{V}_1$, $e_1$, $e_2$ are dimensionless and invariant under affine changes of variable.

The propositions in this work rest on the following nested hypotheses:
\[
I_2 < \infty \Rightarrow V_0,\,V_1 < \infty,\,p_\text{sc}'=p_\text{pp}'=0 \Rightarrow V_0,\,V_1 < \infty,\,p_\text{sc}'=0\Rightarrow V_0,\,V_1 < \infty
\Rightarrow V_0 < \infty
\]
The first implication follows from Corollary~\ref{cor:chain}, the others by definition. Let $\text{BV}=\text{BV}(\R)$ be the space of functions with bounded variation, and $W^{1,1}=W^{1,1}(\R)$ the Sobolev space. Alternatively, we can express the above conditions as follows:
\[
I_2 < \infty \Rightarrow p,\,\widetilde{p}\in W^{1,1} \Rightarrow p,\,\widetilde{p}\in\text{BV},\,p_\text{sc}'=0\Rightarrow p,\,\widetilde{p}\in\text{BV}
\Rightarrow p\in\text{BV}
\]
The two chains agree term by term. Since $p'$ is a measure whenever $p \in \mathrm{BV}$, the product rule gives $\widetilde{p}\,'(\D x) = p(x)\,\D x + (x-\mu)\,p'(\D x)$, so that $\widetilde{p} \in \mathrm{BV}$ if and only if $V_1 < \infty$. Moreover, $p' \in L^1$ means precisely that $p'$ is a finite measure without singular part, that is, $V_0 < \infty$ and $p'_{\mathrm{sc}} = p'_{\mathrm{pp}} = 0$, and then $\widetilde{p}\,' = p + (x-\mu)p' \in L^1$ if and only if $\int |x-\mu|\,|p'(x)|\,\D x = V_1 < \infty$.

\section{Bounds on Shape Functionals}\label{sec:bounds_shape}

In this section, we describe relations between and bounds on the shape functionals $V_0$, $V_1$, $\widetilde{V}_1$, $e_1$ and $e_2$.

Given some random variable $Y$, we set $\|Y\|_q \coloneqq (\E|Y|^q)^{1/q}$, and write $\|Y\|_\infty$ for the essential supremum of $|Y|$. We write $R_0\coloneqq \|X-\mu\|_\infty$ for the support radius of $X$, and $r \coloneqq R_0/\sigma$ for the dimensionless support radius. Note that $r\ge 1$ holds because of $\sigma^2 = \E[(X-\mu)^2] \leq R_0^2$.

\begin{proposition}[Score--displacement duality]\label{prop:duality}
Let $1 \le k < \infty$ and $\tfrac1k + \tfrac1q = 1$. If $p, \widetilde{p} \in W^{1,1}$, then
\[
\mathrm{(i)}\quad V_0 = I_1 \le I_k^{1/k},
\qquad
\mathrm{(ii)}\quad V_1 \le \big\|X-\mu\big\|_q\, I_k^{1/k}.
\]
For $k > 1$, equality in \textup{(i)} holds iff $|\rho|$ is a.s.\ constant, and equality in \textup{(ii)} holds iff $|\rho(x)| \propto |x-\mu|^{q-1}$ a.s., as for the exponential-power laws $p(x) \propto \e^{-|(x-\mu)/\lambda|^q}$. The endpoint $k = 1$,
\[
\mathrm{(iii)}\quad V_1 \le \|X-\mu\|_\infty\, V_0,
\]
holds for $p, \widetilde{p} \in \mathrm{BV}$; equality holds precisely for the uniform law.
\end{proposition}

\begin{proof}
\textup{(i)} is Lyapunov's inequality for the moments of $|\rho(X)|$. Since $p' = \rho\,p$, $V_1 = \E|(X-\mu)\rho(X)|$, and \textup{(ii)} is H\"older's inequality $\E|(X-\mu)\rho(X)| \le \|X-\mu\|_q\,\|\rho(X)\|_k$, with equality, for $k > 1$, precisely when $|X-\mu|^q$ and $|\rho(X)|^k$ are a.s.\ proportional. For \textup{(iii)}, if $R_0 = \infty$ there is nothing to prove. Otherwise $p = 0$ a.e.\ outside $[\mu-R_0,\mu+R_0]$, so $\int \psi\,p'(\D x) = -\int p\,\psi'\,\D x = 0$ for every test function $\psi$ supported outside this interval: the measure $p'$ vanishes there, and $V_1 = \int |x-\mu|\,|p'|(\D x) \le R_0 V_0$. Equality forces $|p'|$ to concentrate on $\{\mu \pm R_0\}$, so $p$ is constant between these points and zero outside.
\end{proof}

\begin{corollary}\label{cor:chain}
If $I_2 < \infty$, then $p, \widetilde{p} \in W^{1,1}$ and
\begin{equation}\label{eq:VleI}
V_0 \le \sqrt{I_2},
\qquad
V_1 \le \sigma\sqrt{I_2} = \frac{1}{\sqrt{e_2}}.
\end{equation}
\end{corollary}

\begin{proof}
$p$ is locally absolutely continuous, and $V_0 + V_1 = \E[(1+|X-\mu|)|\rho(X)|] \le \big(\E[(1+|X-\mu|)^2]\big)^{1/2} I_2^{1/2} < \infty$, so $p, \widetilde{p} \in W^{1,1}$; \eqref{eq:VleI} is Proposition~\ref{prop:duality} with $k = 2$, its first inequality also the one-dimensional case of \cite[Proposition~13.1]{Bobkov2022}.
\end{proof}

\begin{lemma}\label{lem:V1}
Let $p, \widetilde{p} \in \mathrm{BV}$ and $c \in \R$. Then $\widetilde{p}_c \in \mathrm{BV}$, with
\begin{equation}\label{eq:measureid}
\widetilde{p}_c\,'(\D x) = p(x)\,\D x + (x-c)\,p'(\D x),
\end{equation}
and:
\begin{enumerate}
\item[\textup{(i)}] $\int_\R \widetilde{p}_c\,'(\D x) = 0$, that is, $\int_\R (x-c)\,p'(\D x) = -1$; hence $V_1(c) \ge 1$, with equality if and only if $p$ is nondecreasing on $(-\infty,c)$ and nonincreasing on $(c,\infty)$, that is, unimodal with mode $c$;
\item[\textup{(ii)}] $V_1(c) - 1 \le \widetilde{V}_1(c) \le V_1(c) + 1$;
\item[\textup{(iii)}] $|V_1(c) - V_1(c')| \le |c-c'|\,V_0$ and $|\widetilde{V}_1(c) - \widetilde{V}_1(c')| \le |c-c'|\,V_0$.
\end{enumerate}
\end{lemma}

\begin{proof}
$\widetilde{p}_c = \widetilde{p} + (\mu-c)\,p \in \mathrm{BV}$, and \eqref{eq:measureid} is the product rule: for a test function $\psi$, $-\int (x-c)\,p\,\psi'\,\D x = \int (x-c)\,\psi\,p'(\D x) + \int p\,\psi\,\D x$. Since $\widetilde{p}_c \in \mathrm{BV}$ is integrable, it vanishes at $\pm\infty$, so $\int \widetilde{p}_c\,'(\D x) = 0$, which is \textup{(i)} as $\int p = 1$. Then $1 = \big|\int (x-c)\,p'(\D x)\big| \le \int |x-c|\,|p'|(\D x) = V_1(c)$, with equality precisely when the measure $(x-c)\,p'(\D x)$ does not change sign, necessarily being nonpositive: $p' \ge 0$ on $(-\infty,c)$ and $p' \le 0$ on $(c,\infty)$, the stated monotonicity. \textup{(ii)} is the triangle inequality for the total variations of the two measures in \eqref{eq:measureid}, which are $1$ and $V_1(c)$. \textup{(iii)} follows from $\big||x-c| - |x-c'|\big| \le |c-c'|$ and $\widetilde{p}_c - \widetilde{p}_{c'} = (c'-c)\,p$.
\end{proof}

\begin{remark}
If $p, \widetilde{p} \in W^{1,1}$, then $p' = 0$ almost everywhere on $\{p = 0\}$, so that, with $Z \coloneqq (X-c)\,\rho(X)$,
\[
V_1(c) = \E|Z|, \qquad \widetilde{V}_1(c) = \E|1+Z|,
\]
and \textup{(i)} reads $\E[Z] = -1$. Then $V_1(c) = \E|Z| \ge |\E[Z]| = 1$, with equality if and only if $Z \le 0$ almost surely, and \textup{(ii)} follows by taking expectations in $\big||1+Z| - |Z|\big| \le 1$. For $c = \mu$, $\E[Z] = -1$ is the identity $\cov(X,\rho(X)) = -1$ behind the Cram\'er--Rao bound for location: with the Cauchy--Schwarz inequality, $1 = |\E[Z]| \le \E|Z| = V_1 \le \sigma\sqrt{I_2}$, which is $1 \le V_1 \le e_2^{-1/2}$ in Proposition~\ref{prop:ranges}.
\end{remark}

\begin{proposition}\label{prop:ranges}
If $p, \widetilde{p} \in \mathrm{BV}$, then
\begin{equation}\label{eq:ranges}
e_2 \le e_1 \le 3,
\qquad
0 \le e_2 \le 1,
\qquad
1 \le V_1 \le e_2^{-1/2},
\qquad
V_1 - 1 \le \widetilde{V}_1 \le V_1 + 1,
\end{equation}
with $e_1 = 3$ exactly for the uniform law, $e_2 = 1$ exactly for the normal law, and $V_1 = 1$ exactly for unimodal laws where mode and mean $\mu$ coincide, in particular for symmetric unimodal laws; the uniform law has $V_1 = 1$ and $\widetilde{V}_1 = 2$.
\end{proposition}

\begin{proof}
Let $M \coloneqq \sup p$. Since $p \in \mathrm{BV}$ is integrable, it vanishes at $\pm\infty$, so $V_0 \ge 2M$. Since $p \le M$, $\Pr(|X-\mu| \le t) \le \min\{1, 2tM\}$; thus, via layer cake representation,
\[
\sigma^2 = \int_0^\infty 2t\,\Pr\big(|X-\mu| > t\big)\,\D t \ge \int_0^{1/(2M)} 2t\,(1-2tM)\,\D t = \frac{1}{12M^2},
\]
so $\sigma V_0 \ge 2M\sigma \ge 1/\sqrt3$, that is, $e_1 \le 3$ (the inequality $\sigma^2M^2 \ge \tfrac1{12}$ is \cite[Proposition~2.1]{BobkovChistyakov2013}). If $\sigma V_0 = 1/\sqrt3$, the chain is pinched: $V_0 = 2M$ and $\sigma^2 = 1/(12M^2)$. The latter makes the estimate an equality, so $\Pr(|X-\mu| > t) = \max\{0,1-2tM\}$ for all $t$ (both sides are right-continuous and monotone); the density $p(\mu+t) + p(\mu-t)$ of $|X-\mu|$ equals $2M$ a.e.\ on $[0,\tfrac{1}{2M}]$, and $p \le M$ forces $p = M$ a.e.\ on $[\mu - \tfrac1{2M}, \mu + \tfrac{1}{2M}]$ and $p = 0$ elsewhere. Conversely the uniform law has $V_0 = 2M$ and $\sigma^2 = 1/(12M^2)$.

The bounds $1 \le V_1$, with equality exactly for unimodal laws with mode $\mu$, and $V_1 - 1 \le \widetilde{V}_1 \le V_1 + 1$ are Lemma~\ref{lem:V1}\textup{(i)}, \textup{(ii)} at $c = \mu$. For the uniform law on $[a,b]$, $(x-\mu)\,p'(\D x)=-\frac{1}{2}(\delta_a+\delta_b)$ and $p(x)\,\D x$ are mutually singular, so no mass on the right-hand side of \eqref{eq:measureid} cancels and $\widetilde{V}_1 = 1 + V_1 = 2$.

The bounds involving $e_2$ are trivial if $I_2 = \infty$. If $I_2 < \infty$, then \eqref{eq:VleI} reads $e_2 \le e_1$ and $V_1 \le e_2^{-1/2}$; with $V_1 \ge 1$, also $e_2 \le 1$. If $e_2 = 1$, then $V_1 = 1 = e_2^{-1/2}$: $p$ is unimodal with mode $\mu$, so $\rho(x)(x-\mu) \le 0$, and $|\rho(x)| \propto |x-\mu|$ a.s.\ by the equality case of Proposition~\ref{prop:duality}\textup{(ii)} with $k = 2$; hence $\rho(x) = -c(x-\mu)$, the normal law. Conversely the normal law has $\sigma^2 I_2 = 1$.
\end{proof}

\begin{proposition}\label{prop:V1shape}
Let $p, \widetilde{p} \in \mathrm{BV}$.
\begin{enumerate}
\item[\textup{(i)}] For random variables with bounded support:
\[
V_1 \le R_0\,V_0 = \frac{r}{\sqrt{e_1}}
\]
\item[\textup{(ii)}] If $p$ is unimodal with mode $m$, then:
\[
V_1 \le 1 + |m-\mu|\,V_0 \le 1 + \frac{\sqrt3}{\sqrt{e_1}}
\]
\end{enumerate}
\end{proposition}

\begin{proof}
\textup{(i)} is Proposition~\ref{prop:duality}\textup{(iii)} with $\sigma V_0 = e_1^{-1/2}$. Claim \textup{(ii)}: Lemma~\ref{lem:V1}\textup{(i)} at $c = m$ gives $V_1(m) = 1$, Lemma~\ref{lem:V1}\textup{(iii)} gives $V_1 \le V_1(m) + |m-\mu|V_0$, and $|m - \mu| \le \sqrt3\,\sigma$ is the mode--mean inequality of \cite{JohnsonRogers1951}.
\end{proof}

Table~\ref{tab:params} lists numeric values of the parameters for some standard laws; for details on numerical implementation, see Section~\ref{sec:numerics}.

\begin{table}[htbp]
\centering
\begin{tabular}{lcccc}
\toprule
law & $e_1$ & $e_2$ & $V_1$ & $\widetilde{V}_1$ \\
\midrule
\inputrows{table1_rows}
\bottomrule
\end{tabular}
\caption{The shape parameters for some standard laws.}
\label{tab:params}
\end{table}

\section{Exact Formulas for the Residual Error of Sheppard's Corrections}\label{sec:exact}

We denote the integer part of a real number $y$ by $\lfloor y\rfloor$, and the fractional part by $\{y\} \coloneqq y - \lfloor y\rfloor$. Assume a partitioning of the real line into cells $C_k \coloneqq \left[h(k-\alpha),\,h(k+1-\alpha)\right)$, $k \in \Z$, where $h > 0$ is the cell/bin width and $\alpha \in \R$ the grid alignment. We identify the value of the random variable $X$, observed only through the cell of the grid into which it falls, with the midpoint of the cell containing $X$:
\[
X^\ast \coloneqq  h\left\lfloor \frac{X}{h} + \alpha \right\rfloor + h\Big(\frac12 - \alpha\Big)
\]
Since $X^\ast$ is unchanged when $\alpha$ is replaced by $\alpha + 1$, we may assume $\alpha \in [0,1)$. At $\alpha=\frac{1}{2}$, the recorded value is $h\left\lfloor \frac{X}{h} + \alpha \right\rfloor$, rounding to the nearest multiple of $h$. For instance, setting $\alpha = \frac{1}{2}$ and $h=\frac{1}{100}$ yields the usual rounding to two decimal places. The number of decimal places depends on the unit; the relative bin width $\eta = h/\sigma$ does not.

The main results of this work hold for every $\alpha$, with constants independent of the alignment. 

We set $\Bt_k(y) \coloneqq B_k(\{y\})$ with:
\[
B_1(u) = u - \tfrac12,
\qquad
B_2(u) = u^2 - u + \tfrac16,
\qquad
B_3(u) = u^3 - \tfrac32 u^2 + \tfrac12 u
\]
Since $B_2(0) = B_2(1)$ and $B_3(0) = B_3(1) = 0$, $\Bt_2$ is Lipschitz and $\Bt_3$ is continuously differentiable, with $\Bt_2' = 2\Bt_1$ almost everywhere and $\Bt_3' = 3\Bt_2$. On $[0,1]$, $B_2$ ranges over $[-\tfrac{1}{12}, \tfrac16]$, so that $|B_2 - \tfrac{1}{24}| \le \tfrac18$, and $|B_3| \le \tfrac{1}{12\sqrt3}$. The $\Bt_k$ are the periodic Bernoulli functions, with Fourier expansions
\cite[\href{https://dlmf.nist.gov/24.8.E3}{(24.8.3)}]{NIST:DLMF}
\[
\Bt_1(y) = -\frac{1}{\pi}\sum_{n=1}^\infty \frac{\sin 2\pi n y}{n}\ \ (y \notin \Z),
\quad
\Bt_2(y) = \frac{1}{\pi^2}\sum_{n=1}^\infty \frac{\cos 2\pi n y}{n^2},
\quad
\Bt_3(y) = \frac{3}{2\pi^3}\sum_{n=1}^\infty \frac{\sin 2\pi n y}{n^3},
\]
the partial sums of the first being uniformly bounded (for example, by $\mathrm{Si}(\pi)/\pi < 0.59$ \cite[Chapter~II, Section~9]{Zygmund2002}).

Setting $Y \coloneqq X/h + \alpha$ and $D \coloneqq X^\ast - X = h\big(\tfrac12 - \{Y\}\big)$ for the rounding error, we have the following:
\begin{equation}\label{eq:D}
D = -h\,\Bt_1(Y),
\qquad
D^2 = h^2\Big(\Bt_2(Y) + \tfrac{1}{12}\Big),
\qquad
A \coloneqq \E[D^2] - \frac{h^2}{12} = h^2\,\E\big[\Bt_2(Y)\big]
\end{equation}

\begin{lemma}\label{lem:rep}
If $p, \widetilde{p} \in \mathrm{BV}$, then:
\begin{align}
\E[X^\ast] - \E[X] &= \frac{h^2}{2}\int_\R \Bt_2\Big(\frac{x}{h}+\alpha\Big)\,p'(\D x), \label{eq:rep1}\\
A &= -\frac{h^3}{3}\int_\R \Bt_3\Big(\frac{x}{h}+\alpha\Big)\,p'(\D x), \label{eq:rep2}\\
2\cov(X,D) &= h^2\int_\R \Bt_2\Big(\frac{x}{h}+\alpha\Big)\,\widetilde{p}\,'(\D x)
= A + h^2\int_\R \Bt_2\Big(\frac{x}{h}+\alpha\Big)\,(x-\mu)\,p'(\D x)\label{eq:rep3}
\end{align}
Formulas \eqref{eq:rep1} and \eqref{eq:rep2} hold if $p \in \mathrm{BV}$.
\end{lemma}

\begin{proof}
If $F$ is bounded and Lipschitz and $q \in \mathrm{BV}$, then $\int_\R F'q\,\D x = -\int_\R F\,q'(\D x)$: integrate by parts on $[-T,T]$ in the Lebesgue--Stieltjes sense and let $T \to \infty$ by dominated convergence, using $q(\pm\infty) = 0$. Take $q = p$ and $F(x) = \tfrac h2\Bt_2(x/h+\alpha)$, so $F' = \Bt_1(x/h+\alpha)$ a.e.: by \eqref{eq:D}, $\E[D] = -h\int F'p\,\D x = h\int F\,p'(\D x)$, which is \eqref{eq:rep1}. Take $F(x) = \tfrac h3\Bt_3(x/h+\alpha)$, so $F' = \Bt_2(x/h+\alpha)$: $A = h^2\int F'p\,\D x = -h^2\int F\,p'(\D x)$, which is \eqref{eq:rep2}. Finally take $q = \widetilde{p}$ and $F(x) = \tfrac h2\Bt_2(x/h+\alpha)$: since $\E[X-\mu] = 0$, $\cov(X,D) = \E[(X-\mu)D] = -h\int F'\widetilde{p}\,\D x = h\int F\,\widetilde{p}\,'(\D x)$, the first form of \eqref{eq:rep3}; the second follows from \eqref{eq:measureid}.
\end{proof}

\begin{theorem}\label{thm:identity}
If $p, \widetilde{p} \in \mathrm{BV}$, then:
\begin{equation}\label{eq:identity}
\begin{aligned}
\Var[X^\ast] - \frac{h^2}{12} - \Var[X] &= 2\cov(X,D) + A - \big(\E[X^\ast] - \E[X]\big)^2 \\
&= -\frac{h^2}{24} + 2A - \big(\E[X^\ast] - \E[X]\big)^2\\
&\qquad + h^2\int_\R \Big(\Bt_2\Big(\frac{x}{h}+\alpha\Big) - \frac{1}{24}\Big)\,(x-\mu)\,p'(\D x)
\end{aligned}
\end{equation}
\end{theorem}

\begin{proof}
$\Var[X^\ast] = \Var[X] + 2\cov(X,D) + \Var[D]$ and $\Var[D] - h^2/12 = A - \E[D]^2$ give the first line; the second follows from \eqref{eq:rep3} and $\int(x-\mu)p'(\D x) = -1$ (Lemma~\ref{lem:V1}\textup{(i)}).
\end{proof}

We write $\varphi$ for the characteristic function of $X$, $g(t) \coloneqq \varphi'(t) - i\mu\varphi(t) = i\int_\R \widetilde{p}(x)\,\e^{itx}\,\D x$, and set $t_n \coloneqq \frac{2\pi n}{h}$.

\begin{proposition}[Fourier form]\label{prop:fourier}
If $p, \widetilde{p} \in \mathrm{BV}$, then
\begin{equation}\label{eq:fourier}
\begin{aligned}
\E[X^\ast] - \E[X] &= \frac{h}{\pi}\sum_{n=1}^\infty \frac{1}{n}\,\Ima\!\big[\varphi(t_n)\,\e^{2\pi i n\alpha}\big],\\
A &= \frac{h^2}{\pi^2}\sum_{n=1}^\infty \frac{1}{n^2}\,\Rea\!\big[\varphi(t_n)\,\e^{2\pi i n\alpha}\big],\\
2\cov(X,D) &= -\frac{2h}{\pi}\sum_{n=1}^\infty \frac{1}{n}\,\Rea\!\big[g(t_n)\,\e^{2\pi i n\alpha}\big],
\end{aligned}
\end{equation}
with absolutely convergent series.
\end{proposition}

\begin{proof}
Insert the Fourier expansions of $\Bt_1$ and $\Bt_2$ into \eqref{eq:D} and take expectations termwise, which is legitimate by dominated convergence, the partial sums being bounded by a multiple of $1 + |x-\mu|$ and $Y \notin \Z$ almost surely. The series converge absolutely since $|\varphi(t)| \le V_0/|t|$ and $|g(t)| \le \widetilde{V}_1/|t|$, which follow from $\varphi(t) = \tfrac it\int \e^{itx}p'(\D x)$ and $g(t) = -\tfrac1t\int \e^{itx}\,\widetilde{p}\,'(\D x)$, by integration by parts (for $\varphi$, cf.\ \cite[Theorem~2.5.3]{Ushakov1999}).
\end{proof}

\begin{remark}
Combined through \eqref{eq:identity}, these are the formulas of \cite[Theorem~2.3]{Janson2006} for the first two moments, in centered form. The series for the mean and the second moment are also given in \cite[(2.7), (2.8)]{Tricker1984} and \cite[(9), (12), (23)]{Kollar1994}, the former also in \cite[Lemma~4]{UshakovUshakov2017}.
\end{remark}

\section{Error Bounds based on Shape Functionals}\label{sec:main}

Throughout, we denote the bin width in standard deviations by $\eta\coloneqq h/\sigma$.

\begin{proposition}\label{prop:elementary}
For every alignment $\alpha$,
\[
\frac{\left|\E[X^\ast] - \E[X]\right|}{\sigma} \le \frac{\eta}{2},
\qquad
\frac{\left|\Var[X^\ast] - \frac{h^2}{12} - \Var[X]\right|}{\Var[X]} \le \eta + \frac{\eta^2}{6},
\]
that is, $|\E[X^\ast] - \E[X]| \le h/2$ and $|\Var[X^\ast] - h^2/12 - \Var[X]| \le h\sigma + h^2/6$. Both bounds are sharp.
\end{proposition}

\begin{proof}
$|D| \le h/2$ gives $|\E[D]| \le h/2$ and $s^2 \coloneqq \Var[D] \le h^2/4$ by Popoviciu's inequality. From $\Var[X^\ast] - h^2/12 - \Var[X] = 2\cov(X,D) + s^2 - h^2/12$ and Cauchy's inequality $|\cov(X,D)| \le \sigma s$, the modulus is at most $2\sigma s + |s^2 - h^2/12| \le h\sigma + h^2/6$, the maximum over $s \in [0,h/2]$. The bounds are approached by laws concentrating near two points, with $\eta \to 2/m$, $m \in \N$: for cell boundaries $c_1 < c_2$ and $w \to 0$, the law uniform on $[c_1, c_1+w] \cup [c_2, c_2+w]$ has $D \to h/2$ a.s.; the law uniform on $[c_1-w, c_1] \cup [c_2, c_2+w]$ has $D \to \mp h/2$ on the two pieces, $\Var[D] \to h^2/4$, $\sigma \to (c_2-c_1)/2$ and $\cov(X,D) \to \sigma h/2$.
\end{proof}

The error bounds established with the above proposition make no assumptions on the underlying distribution. The bound on the mean is \cite[(9)]{Norton1938}. We now prove bounds on the residual error of Sheppard's corrections subject to constraints on the shape functionals established and analyzed in Sections~\ref{sec:shape_rec}~and~\ref{sec:bounds_shape}.

\begin{theorem}\label{thm:mean}
If $p \in \mathrm{BV}$, then for every alignment $\alpha$
\[
\left|\E[X^\ast] - \E[X]\right| \le \frac{h^2}{16}\,V_0,
\qquad\text{that is,}\qquad
\frac{\left|\E[X^\ast] - \E[X]\right|}{\sigma} \le \frac{\eta^2}{16\sqrt{e_1}};
\]
the first bound requires only $\E|X| < \infty$ in place of finite variance.
\end{theorem}

\begin{proof}
Since $\int p'(\D x) = 0$, \eqref{eq:rep1} reads $\E[X^\ast]-\E[X] = \tfrac{h^2}{2}\int\big(\Bt_2(x/h+\alpha) - \tfrac1{24}\big)p'(\D x)$, and $|\Bt_2 - \tfrac1{24}| \le \tfrac18$. The dimensionless form uses $\sigma V_0 = e_1^{-1/2}$.
\end{proof}

\begin{remark}
Compared with Lemma~5 of \cite{UshakovUshakov2017} and the $m=0$ case of the Theorem in \cite{UshakovUshakov2018}, the above theorem improves the constant $1/12$ to the constant $1/16$. The constant $1/16$ is sharp: the uniform law with $\{L/h\} = \tfrac12$ attains it (Example~\ref{ex:uniform}\textup{(i)}).
\end{remark}

\begin{theorem}\label{thm:var}
If $p, \widetilde{p} \in \mathrm{BV}$, then for every alignment $\alpha$,
\begin{equation}\label{eq:twosided}
-\frac{\eta^2}{24}(1+3V_1) - \frac{\eta^3}{18\sqrt{3e_1}} - \frac{\eta^4}{256\,e_1}
\;\le\; \frac{\Var[X^\ast] - \frac{h^2}{12} - \Var[X]}{\Var[X]} \;\le\;
\frac{\eta^2}{24}(3V_1-1) + \frac{\eta^3}{18\sqrt{3e_1}}.
\end{equation}
In particular
\begin{equation}\label{eq:varabs}
\frac{\left|\Var[X^\ast] - \frac{h^2}{12} - \Var[X]\right|}{\Var[X]} \le \frac{\eta^2}{24}(1+3V_1) + \frac{\eta^3}{18\sqrt{3e_1}} + \frac{\eta^4}{256\,e_1}.
\end{equation}
\end{theorem}

\begin{proof}
In \eqref{eq:identity}, $|2A| \le \tfrac{2h^3}{3}\cdot\tfrac{1}{12\sqrt3}V_0$ by \eqref{eq:rep2}, $(\E[X^\ast]-\E[X])^2 \le (h^2V_0/16)^2$ by Theorem~\ref{thm:mean}, and the last integral has modulus at most $\tfrac18V_1$; divide by $\sigma^2$ and use $\sigma V_0 = e_1^{-1/2}$.
\end{proof}

\begin{remark}\label{rem:varsharp}
Since $V_1 \ge 1$ by Lemma~\ref{lem:V1}\textup{(i)}, the leading term of \eqref{eq:varabs} is at least $\eta^2/6$.
\end{remark}

\begin{corollary}\label{cor:vartilde}
Under the hypotheses of Theorem~\ref{thm:var},
\[
\frac{\left|\Var[X^\ast] - \frac{h^2}{12} - \Var[X]\right|}{\Var[X]} \le \frac{\eta^2}{8}\widetilde{V}_1 + \frac{\eta^3}{36\sqrt{3e_1}} + \frac{\eta^4}{256\,e_1}.
\]
\end{corollary}

\begin{proof}
$\int\widetilde{p}\,'(\D x) = 0$ by Lemma~\ref{lem:V1}\textup{(i)}, so the first form of \eqref{eq:rep3} gives $|2\cov(X,D)| \le \tfrac{h^2}{8}\widetilde{V}_1$. The first line of \eqref{eq:identity} contains $A$ only once; bound $A$ and the squared bias as in the proof of Theorem~\ref{thm:var}.
\end{proof}

\begin{corollary}\label{cor:efficiency}
If $I_2 < \infty$, then for every alignment $\alpha$
\[
\frac{\left|\E[X^\ast] - \E[X]\right|}{\sigma} \le \frac{\eta^2}{16\sqrt{e_2}},
\qquad
\frac{\left|\Var[X^\ast] - \frac{h^2}{12} - \Var[X]\right|}{\Var[X]} \le \frac{\eta^2}{24}\Big(1 + \frac{3}{\sqrt{e_2}}\Big) + \frac{\eta^3}{18\sqrt{3e_2}} + \frac{\eta^4}{256\,e_2}.
\]
\end{corollary}

\begin{proof}
Insert \eqref{eq:VleI} into Theorem~\ref{thm:mean} and \eqref{eq:varabs}, using $e_1 \ge e_2$ in the lower-order terms.
\end{proof}

\begin{corollary}\label{cor:shape}
If $p, \widetilde{p} \in \mathrm{BV}$, then for every alignment $\alpha$,
\[
\frac{\left|\Var[X^\ast] - \frac{h^2}{12} - \Var[X]\right|}{\Var[X]} \le \frac{\eta^2}{24}(1+3\Lambda) + \frac{\eta^3}{18\sqrt{3e_1}} + \frac{\eta^4}{256\,e_1},
\]
where $\Lambda = r/\sqrt{e_1}$ if $X$ has support radius $r\sigma$, and $\Lambda = 1 + \sqrt3/\sqrt{e_1}$ if $p$ is unimodal.
\end{corollary}

\begin{proof}
Proposition~\ref{prop:V1shape} in \eqref{eq:varabs}.
\end{proof}

\begin{example}[The uniform law]\label{ex:uniform}
For the uniform law on $[a,b]$, $p' = \tfrac1L(\delta_a - \delta_b)$ with $L \coloneqq b-a$, $\sigma = L/\sqrt{12}$, $V_0 = 2/L$, $e_1 = 3$, $e_2 = 0$, $V_1 = 1$ and $\widetilde{V}_1 = 2$. Let $\ell \coloneqq L/h$, and let
\[
u_- \coloneqq \Big\{\frac ah + \alpha\Big\},
\qquad
u_+ \coloneqq \Big\{\frac bh + \alpha\Big\} = \{u_- + \ell\}
\]
be the positions of the endpoints within their cells. Inserting $p'$, $a-\mu = -L/2$ and $b-\mu = L/2$ into \eqref{eq:rep1}, \eqref{eq:rep2} and \eqref{eq:identity}, where the constant $-h^2/24$ cancels against the contribution of $\tfrac1{24}$, gives for every alignment, with $\delta_1 \coloneqq \E[X^\ast] - \E[X]$,
\begin{align*}
\E[X^\ast] - \E[X] &= \frac{h^2}{2L}\big[B_2(u_-) - B_2(u_+)\big],\\
\Var[X^\ast] - \frac{h^2}{12} - \Var[X] &= \frac{2h^3}{3L}\big[B_3(u_+) - B_3(u_-)\big] - \frac{h^2}{2}\big[B_2(u_-) + B_2(u_+)\big] - \delta_1^2 .
\end{align*}
Consequently:
\begin{enumerate}
\item[\textup{(i)}] With $f \coloneqq \{\ell\}$, $B_2(u_-) - B_2(u_+)$ equals $f(1-f-2u_-)$ if $u_-+f<1$ and $(1-f)(2u_-+f-2)$ otherwise, both of modulus at most $f(1-f)$, attained when an endpoint lies on a cell boundary. Hence
\[
\sup_\alpha \left|\E[X^\ast] - \E[X]\right| = \frac{h^2}{2L}\{\ell\}(1-\{\ell\}) \le \frac{h^2}{8L} = \frac{h^2}{16}V_0,
\]
with equality if and only if $\{\ell\} = \tfrac12$ (also computed in \cite[(37), (38)]{Kollar1994}): the constant of Theorem~\ref{thm:mean} is attained. In units of $\sigma$ the supremum is $\frac{\eta^2}{4\sqrt3}\{\ell\}(1-\{\ell\})$.
\item[\textup{(ii)}] Plugging $V_1 = 1$ and $e_1 = 3$ into \eqref{eq:twosided} yields (for any $\ell$)
\[
-\frac{\eta^2}{6} - \frac{\eta^3}{54} - \frac{\eta^4}{768} \le \frac{\Var[X^\ast] - \frac{h^2}{12} - \Var[X]}{\Var[X]} \le \frac{\eta^2}{12} + \frac{\eta^3}{54}.
\]
The leading terms $-\eta^2/6$ and $\eta^2/12$ are the extremes found in \cite[(41)]{Kollar1994} for $L \gg h$.
\end{enumerate}
\end{example}

\begin{example}[The exponential law]\label{ex:exponential}
Let $X$ have density $\lambda\e^{-\lambda(x-x_0)}$ on $(x_0,\infty)$, so that $\mu = x_0 + 1/\lambda$, $\sigma = 1/\lambda$, $\eta = \lambda h$, $V_0 = 2\lambda$, $e_1 = \tfrac14$, $e_2 = 0$, $V_1 = 1 + 2/\e$ and $\widetilde{V}_1 = 2 + 2\e^{-2}$. Note that $e_2 = 0$ because $p$ jumps at $x_0$, so that $I_2 = \infty$: this is the Fisher information about the location $x_0$, and not the Fisher information $\lambda^{-2}$ about the rate $\lambda$.

Let $u \coloneqq \{x_0/h + \alpha\}$ be the position of the jump within its cell, $q \coloneqq \e^{-\eta}$ and $w \coloneqq q^{1-u}/(1-q)$. The cell containing $x_0$ has probability $1 - q^{1-u}$ and midpoint $x_0 + h(\tfrac12-u)$; the $k$th cell to its right has probability $q^{k-u}(1-q)$ and midpoint $x_0 + h(k + \tfrac12 - u)$. With $s \coloneqq \tfrac12 - u$, $\sum_{k\ge1}kq^k = q/(1-q)^2$ and $\sum_{k\ge1}k^2q^k = q(1+q)/(1-q)^3$, one finds $\E[X^\ast] - x_0 = hs + hw$ and $\E[(X^\ast-x_0)^2] = h^2s^2 + h^2w\big(\tfrac{1+q}{1-q} + 2s\big)$; the terms in $s$ cancel in the variance, and $(1+q)/(1-q) = \coth(\eta/2)$. Hence, for every alignment,
\[
\frac{\E[X^\ast]-\E[X]}{\sigma} = \eta\big(\tfrac12 - u\big) + \eta w - 1,
\qquad
\frac{\Var[X^\ast] - \frac{h^2}{12} - \Var[X]}{\Var[X]} = \eta^2 w\Big(\coth\frac\eta2 - w\Big) - \frac{\eta^2}{12} - 1 .
\]
These formulas are also given in \cite[(5.1), (5.2)]{Tricker1984b}, with lattice position $a = \tfrac12 - u$.
\begin{enumerate}
\item[\textup{(i)}] The relative bias $f(u) \coloneqq \eta(\tfrac12-u) + \eta w - 1$ has $f' = \eta(\eta w - 1)$ and $f'' = \eta^3w > 0$: it is convex in $u$, smallest at $u^\ast = 1 + \eta^{-1}\ln((1-q)/\eta)$, where $\eta w = 1$, and largest at the endpoint $u = 0$ (and $f(0) = f(1-)$ by periodicity). Since $f(0) + f(u^\ast) = t\coth t - 1 - \ln(\sinh t/t)$ with $t = \eta/2$ vanishes at $0$ and has derivative $(\sinh^2t - t^2)/(t\sinh^2t) > 0$, $f(0) \ge |f(u^\ast)|$, and
\begin{align*}
\sup_\alpha\frac{\left|\E[X^\ast]-\E[X]\right|}{\sigma} &= \frac\eta2 + \frac{\eta}{\e^\eta - 1} - 1 = \sum_{k\ge1}\frac{B_{2k}\,\eta^{2k}}{(2k)!} = \frac{\eta^2}{12} - \frac{\eta^4}{720} + \cdots,\\
\inf_\alpha\frac{\E[X^\ast]-\E[X]}{\sigma} &= \ln\frac{\eta}{1-\e^{-\eta}} - \frac\eta2 = -\frac{\eta^2}{24} + \frac{\eta^4}{2880} - \cdots,
\end{align*}
with $B_{2k} = B_{2k}(0)$ the Bernoulli numbers.
\item[\textup{(ii)}] $\Var[X^\ast]/\sigma^2 = \eta^2w(\coth(\eta/2) - w)$ is a concave quadratic in $w$, which ranges over $[q/(1-q),\,1/(1-q))$ as $u$ ranges over $[0,1)$; its vertex $w^\ast = \tfrac12\coth(\eta/2)$ is interior, reached at $u^{\ast\ast} = 1 + \eta^{-1}\ln((1+q)/2)$, and both endpoint values equal $\eta^2q/(1-q)^2 = \eta^2/(4\sinh^2(\eta/2))$, the value at $u = 0$. Hence
\[
\frac{\eta^2}{4\sinh^2(\eta/2)} - \frac{\eta^2}{12} - 1 \le \frac{\Var[X^\ast] - \frac{h^2}{12} - \Var[X]}{\Var[X]} \le \frac{\eta^2}{4}\coth^2\frac\eta2 - \frac{\eta^2}{12} - 1,
\]
both bounds attained for every $\eta$, with expansions $-\tfrac{\eta^2}{6} + \tfrac{\eta^4}{240} - \cdots$ and $\tfrac{\eta^2}{12} + \tfrac{\eta^4}{240} - \cdots$.
\end{enumerate}
The exact worst-case coefficients of $\eta^2$ are thus $\tfrac1{12}$ for the mean and $\tfrac16$ for the variance. Theorem~\ref{thm:mean} gives $1/(16\sqrt{e_1}) = \tfrac18$; Theorem~\ref{thm:var} gives $(1+3V_1)/24 = (4+6/\e)/24 \approx 0.259$ and Corollary~\ref{cor:vartilde} gives $\widetilde{V}_1/8 \approx 0.284$; the unimodal branch of Corollary~\ref{cor:shape} gives $(4+6\sqrt3)/24 \approx 0.600$; Corollary~\ref{cor:efficiency} is vacuous, as $e_2 = 0$.
\end{example}

\section{Asymptotic Error for Densities with and without Jumps}\label{sec:asymptotics}

\begin{theorem}\label{thm:atoms}
Let $p, \widetilde{p} \in \mathrm{BV}$ with $p'_{\mathrm{sc}} = 0$, write $p'_{\mathrm{pp}} = \sum_j s_j\,\delta_{x_j}$, the $s_j$ being the jumps of $p$, and put $u_j \coloneqq \{x_j/h + \alpha\}$ and $V_{k,\mathrm{at}} \coloneqq \sum_j |x_j-\mu|^k\,|s_j| \le V_k$. Then, uniformly in the alignment, as $h \to 0$,
\begin{align*}
\E[X^\ast] - \E[X] &= \frac{h^2}{2}\sum_j s_j\,B_2(u_j) + o(h^2),\\
\Var[X^\ast] - \frac{h^2}{12} - \Var[X] &= h^2\sum_j (x_j-\mu)\,s_j\,B_2(u_j) + o(h^2).
\end{align*}
Consequently
\begin{align*}
\limsup_{h\to0}\,\sup_\alpha\frac{\left|\E[X^\ast]-\E[X]\right|}{h^2} &\le \frac{V_0 + 2V_{0,\mathrm{at}}}{48},\\
\limsup_{h\to0}\,\sup_\alpha\frac{\left|\Var[X^\ast]-\frac{h^2}{12}-\Var[X]\right|}{h^2} &\le \frac{1 + V_1 + 2V_{1,\mathrm{at}}}{24},
\end{align*}
which fall short of the constants $V_0/16$ and $(1+3V_1)/24$ of Theorems~\ref{thm:mean} and~\ref{thm:var} unless $V_{0,\mathrm{at}} = V_0$, respectively $V_{1,\mathrm{at}} = V_1$, that is, unless $p$ is a step function. In particular both residuals are $o(h^2)$ if $p, \widetilde{p} \in W^{1,1}$.
\end{theorem}

\begin{proof}
If $f$ is bounded, $1$-periodic and $\int_0^1 f = 0$, then $\sup_\alpha\big|\int_\R f(x/h+\alpha)\,g(x)\,\D x\big| \to 0$ as $h \to 0$ for every $g \in L^1(\R)$: for the indicator of an interval the integral is at most $h\int_0^1|f|$, since $f$ integrates to zero over full periods; step functions are dense in $L^1(\R)$. Apply this with $f = \Bt_2$, to $g = p'_{\mathrm{ac}}$ in \eqref{eq:rep1} and to $g \coloneqq (x-\mu)p'_{\mathrm{ac}}$ in \eqref{eq:identity}, where $\int g\,\D x = -1 - \sum_j (x_j-\mu)s_j$ by Lemma~\ref{lem:V1}\textup{(i)} cancels the constant $-\tfrac{h^2}{24}$; $2A = O(h^3)$ by \eqref{eq:rep2} and $(\E[X^\ast]-\E[X])^2 = O(h^4)$ by \eqref{eq:rep1}, since $\Bt_2$ and $\Bt_3$ are bounded. For the consequences, write $B_2(u_j) = (B_2(u_j) - \tfrac1{24}) + \tfrac{1}{24}$, use $|B_2 - \tfrac1{24}| \le \tfrac18$, $\big|\sum_j s_j\big| = \big|\int p'_{\mathrm{ac}}\,\D x\big| \le V_0 - V_{0,\mathrm{at}}$ and $\big|\sum_j (x_j-\mu)s_j\big| = \big|1 + \int (x-\mu)\,p'_{\mathrm{ac}}\,\D x\big| \le 1 + V_1 - V_{1,\mathrm{at}}$.
\end{proof}

\begin{remark}
If $p$ is $m$ times differentiable with $p^{(m)} \in \mathrm{BV}$, $m \ge 1$, the bias of the mean is $O(h^{m+2})$ \cite[(2)]{UshakovUshakov2018}.
\end{remark}

\begin{remark}[The exponential law, continued]\label{rem:exponential}
For the exponential law of Example~\ref{ex:exponential}, $p'(\D x) = \lambda\,\delta_{x_0}(\D x) - \lambda\,p(x)\,\D x$ has the single atom $\lambda\delta_{x_0}$, with $(x_0-\mu)\lambda = -1$, and $p'_{\mathrm{ac}}$ and $(x-\mu)p'_{\mathrm{ac}}$ are of bounded variation, so that the remainders in Theorem~\ref{thm:atoms} are $O(h^3)$ by integration by parts. Uniformly in the alignment,
\[
\frac{\E[X^\ast]-\E[X]}{\sigma} = \frac{\eta^2}{2}B_2(u) + O(\eta^3),
\qquad
\frac{\Var[X^\ast] - \frac{h^2}{12} - \Var[X]}{\Var[X]} = -\eta^2B_2(u) + O(\eta^3),
\]
in agreement with the expansions of Example~\ref{ex:exponential}, since $B_2(0) = \tfrac16$ and $\min B_2 = -\tfrac1{12}$.
\end{remark}

\begin{example}[The normal law]\label{ex:normal}
For the normal law, $\varphi(t) = \e^{i\mu t - \sigma^2t^2/2}$, $g(t) = -\sigma^2t\,\varphi(t)$, and $p, \widetilde{p} \in W^{1,1}$ with $e_2 = 1$. Put $c \coloneqq 2\pi^2/\eta^2$, and let $\theta \coloneqq \mu/h + \alpha$ be the position of the mean on the grid. At $t_n = 2\pi n/h$, $\varphi(t_n)\,\e^{2\pi i n\alpha} = \e^{-cn^2}\e^{2\pi i n\theta}$, so \eqref{eq:fourier} gives $A = \tfrac{h^2}{\pi^2}\sum_n n^{-2}\e^{-cn^2}\cos(2\pi n\theta)$, $2\cov(X,D) = 4\sigma^2\sum_n \e^{-cn^2}\cos(2\pi n\theta)$ and, with the first line of \eqref{eq:identity}, for every alignment,
\begin{align*}
\frac{\E[X^\ast] - \E[X]}{\sigma} &= \frac{\eta}{\pi}\sum_{n=1}^\infty \frac{\e^{-cn^2}}{n}\,\sin(2\pi n\theta),\\
\frac{\Var[X^\ast] - \frac{h^2}{12} - \Var[X]}{\Var[X]} &= \sum_{n=1}^\infty \Big(4 + \frac{\eta^2}{\pi^2n^2}\Big)\e^{-cn^2}\cos(2\pi n\theta) - \Big(\frac{\E[X^\ast] - \E[X]}{\sigma}\Big)^2 .
\end{align*}
The series for the mean is Fisher's \cite[Section~4]{Hald2001}; both series are given, for $\mu = 0$, in \cite[(3.3), (3.4)]{Tricker1984}. Both residuals are thus $O(\e^{-2\pi^2/\eta^2})$ as $h \to 0$, uniformly in the alignment, smaller than any power of $\eta$.
\end{example}

Put
\[
\vartheta(\eta) \coloneqq \sum_{n=1}^\infty \e^{-cn^2} = \sum_{n=1}^\infty \e^{-2\pi^2n^2/\eta^2} \le \Big(1 + \frac{\eta^2}{4\pi^2}\Big)\e^{-2\pi^2/\eta^2},
\]
the bound following from $\sum_{n\ge2}\e^{-cn^2} \le \int_1^\infty x\e^{-cx^2}\,\D x = \e^{-c}/(2c)$.

\begin{proposition}\label{prop:normal}
If $X$ is normal, then for every alignment $\alpha$, with $E_1$ the exponential integral,
\begin{gather*}
\frac{\left|\E[X^\ast] - \E[X]\right|}{\sigma} \le \frac{\eta}{\pi}\Big(\e^{-c} + \frac12 E_1(c)\Big) < \frac{\eta}{\pi}\Big(1 + \frac12\ln\big(1 + \tfrac1c\big)\Big)\e^{-c},\\
\frac{\left|\Var[X^\ast] - \frac{h^2}{12} - \Var[X]\right|}{\Var[X]} \le \Big(4 + \frac{\eta^2}{\pi^2}\big(1 + \vartheta(\eta)\big)\Big)\vartheta(\eta).
\end{gather*}
\end{proposition}

\begin{proof}
Taking absolute values in Example~\ref{ex:normal}, $|\E[X^\ast]-\E[X]|/\sigma \le \tfrac \eta\pi\sum_n n^{-1}\e^{-cn^2} \le \tfrac \eta\pi\big(\e^{-c} + \int_1^\infty x^{-1}\e^{-cx^2}\,\D x\big) = \tfrac \eta\pi\big(\e^{-c} + \tfrac12E_1(c)\big)$, the summand being decreasing, and $E_1(c) < \e^{-c}\ln(1 + 1/c)$ \cite[\href{https://dlmf.nist.gov/6.8.E1}{(6.8.1)}]{NIST:DLMF}. In the variance formula, the series has modulus at most $(4 + \eta^2/\pi^2)\vartheta(\eta)$ and the squared bias at most $(\eta^2/\pi^2)\vartheta(\eta)^2$.
\end{proof}

\begin{remark}
The explicit bound $\tfrac{\eta}{\pi}\big(1 + \tfrac{\eta^2}{4\pi^2}\big)\e^{-c}$, which also follows from $\tfrac{\eta}{\pi}\vartheta(\eta)$ and the estimate of $\vartheta$ above, is Theorem~6 of \cite{UshakovUshakov2017} and Theorem~1 of \cite{UshakovUshakov2017b}, stated there for normal noise added to an arbitrary variable; the proofs pass through the $E_1$ form and then use $E_1(c) < \e^{-c}/c$. Theorem~1 of \cite{UshakovUshakov2022} has the weaker factor $1 + \eta^2/(2\pi^2)$. Since $\ln(1 + 1/c) < 1/c$, the $E_1$ form is sharper than this explicit bound for every $\eta$, and as $\eta \to \infty$ it grows like $\ln\eta$, whereas $\vartheta(\eta)$ grows like $\eta/\sqrt{8\pi}$. The variance bound admits no such refinement, since $|g(t_n)| = \sigma^2t_n|\varphi(t_n)|$ cancels the factor $n^{-1}$. The leading term $\tfrac{\eta}{\pi}\e^{-c}$ of the bound on the mean is sharp: $\sup_\alpha|\E[X^\ast] - \E[X]|/\sigma > \tfrac{\eta}{\pi}\big(\e^{-c} - \tfrac13\big(1 + \tfrac1{3c}\big)\e^{-9c}\big)$ \cite[Theorem~2]{UshakovUshakov2017b}.
\end{remark}

\section{Numerical Comparison}\label{sec:numerics}

The shape parameters of Table~\ref{tab:params} are computed from the definitions of Section~\ref{sec:shape_rec}: $V_0$, $V_1$ and $\widetilde{V}_1$ by adaptive quadrature (QUADPACK, relative tolerance $10^{-10}$) of $|p'|$, $|x-\mu|\,|p'|$ and $|p + (x-\mu)p'|$ over the interior of the support, plus the contributions $|s_j|$ and $|x_j-\mu|\,|s_j|$ of the jumps $s_j$ of $p$ for the uniform and exponential laws; $e_1 = 1/(\sigma V_0)^2$ and $e_2 = 1/(\sigma^2 I_2)$ with the Fisher information in closed form, $I_2 = 1$ (normal), $1/(k-2)$ (gamma with shape $k$), $(\nu+1)/(\nu+3)$ (Student's $t_\nu$), $1/3$ (logistic), $1$ (Laplace with scale $1$) and $I_2 = \infty$ (uniform, exponential). Closed forms serve as checks: all laws listed are unimodal, so $V_0 = 2\max p$ and $e_1 = 1/(2\sigma\max p)^2$, which gives $3$, $\pi/2$, $12/\pi^2$, $1/2$ and $1/4$ for the uniform, normal, logistic, Laplace and exponential laws; $V_1 = 1$ for the symmetric laws (Proposition~\ref{prop:ranges}), and $V_1 = 1 + 2\big[(\mu - m)\,p(m) - \Pr(m < X \le \mu)\big]$ for a unimodal law with mode $m \le \mu$, since $\int (x-\mu)\,p'(\D x) = -1$ (Lemma~\ref{lem:V1}\textup{(i)}) and $p'$ changes sign only at $m$; $\widetilde{V}_1 = 2$, $4/\sqrt{2\pi\e}$, $2/\e$ and $2 + 2\e^{-2}$ for the uniform, normal, Laplace and exponential laws. Quadrature and closed forms agree to $10^{-15}$.

Tables~\ref{tab:eta005}, \ref{tab:eta16} and~\ref{tab:eta4} evaluate the bounds of Section~\ref{sec:main} for the laws of Table~\ref{tab:params} at $\eta \in \{0.05, 1.6, 4\}$. The value 0.05 is ``small'', but not so small that all values in the table would be negligible; 1.6 is the value at which, according to \cite[Section~3]{Heitjan1989}, Sheppard's correction can no longer be trusted; 4 is ``large'' and precisely the value beyond which Theorem~\ref{thm:mean} gives nothing better than $\eta/2$ for the residual of the mean in case of the exponential law. The tables contain all terms and the exact shape parameters, and compare them with the exact envelopes
\[
\sup_\alpha \frac{\left|\E[X^\ast] - \E[X]\right|}{\sigma}
\qquad\text{and}\qquad
\sup_\alpha \frac{\left|\Var[X^\ast] - \frac{h^2}{12} - \Var[X]\right|}{\Var[X]}.
\]
All laws listed are unimodal, so the unimodal branch of Corollary~\ref{cor:shape} applies; for the uniform law, the bounded-support branch coincides with Theorem~\ref{thm:var}, as $\Lambda = r/\sqrt{e_1} = 1$. The envelopes are computed from the cell sums $\E[X^\ast] = \sum_k c_k \Pr(X \in C_k)$ and $\E[(X^\ast)^2] = \sum_k c_k^2 \Pr(X \in C_k)$ over the cells $C_k$, on which $X^\ast$ takes the value $c_k \coloneqq h(k + \tfrac12 - \alpha)$; these sums are exact, only the tails are cut where they contribute less than $10^{-11}$. The supremum over the alignment is taken on a grid with local refinement; the closed forms of Examples~\ref{ex:uniform} and~\ref{ex:exponential} serve as a check. Entries below $10^{-9}$ are marked as such.

Three regimes emerge. At $\eta = 0.05$, Theorems~\ref{thm:mean} and~\ref{thm:var} exceed the envelopes of the two laws with jumps by factors between $1.2$ and $2.6$ (for the uniform law, the constant of Theorem~\ref{thm:mean} is attained only for $\{L/h\} = \tfrac12$, whereas $\{L/h\} = 0.28$ here); the envelopes of the other laws are of order $\eta^3$ and $\eta^4$ for the Laplace law, whose derivative has a jump, and below $10^{-9}$ otherwise, in accordance with Theorem~\ref{thm:atoms} and Example~\ref{ex:normal}. At $\eta = 1.6$, the terms of order $\eta^3$ and $\eta^4$ make up between $17\%$ and $36\%$ of the bound of Theorem~\ref{thm:var}, and Corollary~\ref{cor:vartilde} gives the smallest variance bound for every law but the uniform one. At $\eta = 4$, every bound on the mean is at most $\eta/2$, since $\eta^2/(16\sqrt{e_i}) \le \eta/2$ precisely when $\eta \le 8\sqrt{e_i}$, $i = 1, 2$, and $8\sqrt{e_1} = 4$ for the exponential law; the variance bounds fall below $\eta + \eta^2/6$ only for $\eta$ up to $2.9$ (exponential law), $4.8$ (Laplace law) and $5.9$ to $6.7$ (remaining laws), beyond which the elementary bounds are the only informative ones.

\begin{table}[htbp]
\centering
\scriptsize
\setlength{\tabcolsep}{2.5pt}\medmuskip=2mu
\newcommand{\etatablehead}{%
\toprule
& \multicolumn{4}{c}{mean, in units of $\sigma$} & \multicolumn{6}{c}{variance, relative} \\
\cmidrule(lr){2-5}\cmidrule(lr){6-11}
law & $\frac{\eta}{2}$ & Thm.~\ref{thm:mean} & Cor.~\ref{cor:efficiency} & exact & $\eta + \frac{\eta^2}{6}$ & Thm.~\ref{thm:var} & Cor.~\ref{cor:vartilde} & Cor.~\ref{cor:efficiency} & Cor.~\ref{cor:shape} & exact \\
\midrule}
\begin{tabular}{lcccccccccc}
\etatablehead
\inputrows{table_eta005_rows}
\bottomrule
\end{tabular}
\caption{Bounds on the residual error of Sheppard's corrections at $\eta = 0.05$ for the laws of Table~\ref{tab:params}, against the exact envelopes over all alignments (exact). Mean: Proposition~\ref{prop:elementary}, Theorem~\ref{thm:mean}, Corollary~\ref{cor:efficiency}. Variance: Proposition~\ref{prop:elementary}, Theorem~\ref{thm:var}, Corollaries~\ref{cor:vartilde}, \ref{cor:efficiency} and~\ref{cor:shape} (unimodal branch). The smallest valid bound of each row is in bold, together with any bound that agrees with it to the digits shown; entries marked --- are vacuous ($e_2 = 0$).}
\label{tab:eta005}

\bigskip
\begin{tabular}{lcccccccccc}
\etatablehead
\inputrows{table_eta16_rows}
\bottomrule
\end{tabular}
\caption{As Table~\ref{tab:eta005}, at $\eta = 1.6$.}
\label{tab:eta16}

\bigskip
\begin{tabular}{lcccccccccc}
\etatablehead
\inputrows{table_eta4_rows}
\bottomrule
\end{tabular}
\caption{As Table~\ref{tab:eta005}, at $\eta = 4$.}
\label{tab:eta4}
\end{table}

\clearpage

\section{Conclusion and Future Work}\label{sec:conclusion}

We have bounded the residual errors of Sheppard's corrections to the mean and the variance for a fixed bin width and every alignment of the grid. Without assumptions on the law, no bound better than order $\eta$ holds (Proposition~\ref{prop:elementary}). If $p$ and $\widetilde{p}$ have bounded variation, the representation of Section~\ref{sec:exact} through periodic Bernoulli functions gives bounds of order $\eta^2$: the bias of the mean is at most $\eta^2/(16\sqrt{e_1})$ standard deviations, a constant attained by uniform laws, and the relative error of the variance is at most $\eta^2(1+3V_1)/24$ to leading order. The constants are dimensionless shape parameters of the density, related to each other and to the efficiency $e_2$ of the sample mean by the inequalities of Section~\ref{sec:bounds_shape}. If the derivative of the density has no singular continuous part, a residual of exact order $\eta^2$ arises only from its jumps (Theorem~\ref{thm:atoms}). 

The bound of Theorem~\ref{thm:mean} is smaller than the elementary bound $\eta/2$ if $\eta < 8\sqrt{e_1}$. For the standard laws of Section~\ref{sec:numerics}, this is fulfilled whenever $\eta < 4$. Also, the bound of Corollary~\ref{cor:vartilde} is smaller than $\eta + \eta^2/6$ up to $\eta = 4$, except for the exponential law, where this holds up to $\eta = 2.9$. For the five smooth laws, all bounds are conservative: the smallest ones exceed the exact residuals by more than five orders of magnitude at $\eta = 0.05$.

\emph{Hypothesis tests.} The bounds translate into the level of tests based on sample moments. The bias shifts the standardized sample mean of $n$ rounded observations by at most $\sqrt n\,\eta^2/(16\sqrt{e_1})$, so a test of the mean keeps its level approximately as long as $n$ is small compared with $256\,e_1/\eta^4$, and for much larger $n$ if the density has no jumps (Theorem~\ref{thm:atoms}). 
This gives an analytical counterpart to the simulations of \textcite{UshakovUshakov2022}, in which tests based on sample moments keep their level at sample sizes where tests based on the empirical distribution function have lost it.

\emph{Estimating the shape parameters.} In practice the bounds require upper bounds on $V_0$ and $V_1$, or lower bounds on $e_1$ and $e_2$. These cannot come from data alone: an arbitrarily small change of the law can make the total variation or the Fisher information of its density arbitrarily large, so that, as for the Fisher information and the number of modes \cite{Donoho1988}, data provide only lower confidence bounds. Shape constraints are therefore needed. Log-concavity is a natural one: it gives $e_1 \ge \tfrac14$, with equality for the exponential law, and hence bounds free of unknown parameters; which other classes admit such bounds remains to be seen.

\emph{Other shape parameters.} The score--displacement duality of Proposition~\ref{prop:duality} bounds $V_1$ by $\|X-\mu\|_q\,I_k^{1/k}$ for every $k$, with equality for the exponential-power laws $p(x) \propto \e^{-|(x-\mu)/\lambda|^q}$. The indices $\big(\|X-\mu\|_q\,I_k^{1/k}\big)^{-2}$ thus form a family whose extremal laws range from the uniform law ($k \to 1$) through the normal law ($k = 2$, the index $e_2$) to the Laplace law ($k \to \infty$), and the infimum over $k$ may bound $V_1$ better than any single index. Densities with $p^{(m)} \in \mathrm{BV}$ should likewise admit bounds of order $\eta^{m+2}$ through the higher periodic Bernoulli functions, with constants in the spirit of Theorem~\ref{thm:mean}, and a quantitative form of Theorem~\ref{thm:atoms} with an explicit remainder.

\emph{Other grids.} Further directions are multivariate grids and the corrections for covariances, the non-uniformly spaced grids of \textcite{Chen2021}, and the choice of noise added before rounding \cite{UshakovUshakov2017,Samsonov2019}.

\section*{Tool and Computational Resource Disclosure}

The authors support the Leiden Declaration on Artificial Intelligence and Mathematics \cite{LeidenDeclaration}. The authors used generative AI tools \cite{ClaudeFable51Opus55} to improve language and readability across most of the manuscript, support a substantial portion of the coding work and draft or rewrite text in some parts of the manuscript. The authors have reviewed, edited, and verified all generated content and take full responsibility for the accuracy and integrity of this publication.

Numerical computations were implemented via the statistical programming language R \cite{R2026}.

\printbibliography

\end{document}